\documentclass[11pt,reqno,letterpaper]{amsart}
\usepackage[T1]{fontenc}
\usepackage{lmodern}
\usepackage{amsmath,amssymb,mathtools}
\usepackage[textwidth=6.5in,textheight=9.2in,centering,headheight=14pt]{geometry}
\usepackage{microtype}
\usepackage{enumitem}
\usepackage[hidelinks]{hyperref}
\hypersetup{
  pdftitle={Universal Bounds for Harmonic Measure in Planar Domains},
  pdfauthor={Dmitry Beliaev, Ilia Binder, Peter W. Jones, Stanislav Smirnov}
}
\numberwithin{equation}{section}
\newtheorem{maintheorem}{Theorem}

\newtheorem{maincorollary}[maintheorem]{Corollary}
\newtheorem{lemma}{Lemma}

\theoremstyle{remark}

\newcommand{\D}{\mathbb{D}}
\newcommand{\C}{\mathbb{C}}

\DeclareMathOperator{\dist}{dist}
\DeclareMathOperator{\diam}{diam}
\DeclareMathOperator{\supp}{supp}

\setlist[enumerate]{label=(\roman*),leftmargin=*,itemsep=0.2em,topsep=0.4em}
\allowdisplaybreaks[1]

\title[Universal bounds for harmonic measure in planar domains]{Universal Bounds for Harmonic Measure in Planar Domains}
\author[D. Beliaev]{Dmitry Beliaev}
\address{Mathematical Institute, University of Oxford, Oxford, UK}
\email{belyaev@maths.ox.ac.uk}
\author[I. Binder]{Ilia Binder}
\address{Department of Mathematics, University of Toronto, Toronto, ON, Canada}
\email{ilia.binder@utoronto.ca}
\author[P. W. Jones]{Peter W. Jones}
\address{Department of Mathematics, Yale University, New Haven, CT, USA}
\author[S. Smirnov]{Stanislav Smirnov}
\address{Section de math\'ematiques, Universit\'e de Gen\`eve, Geneva, Switzerland}
\email{stanislav.smirnov@unige.ch}

\begin{document}

\begin{abstract}
We prove a polynomial version of fractal approximation for
harmonic measure: the universal dimension spectrum of harmonic
measure in planar domains is the supremum of the corresponding
spectra for Julia sets of polynomials in the shift locus.
The result also holds for exact dimension spectra.

Combined with a theorem of Binder, Makarov and Smirnov,
this shows that, for $\alpha\ge1$, the universal spectrum
for arbitrary planar domains coincides with that for simply
connected domains, confirming their conjecture.
In particular, the bound of Binder, Ivrii, Prause and Smirnov for the
universal integral means spectrum implies
\[
  \Phi(\alpha)\mathrel{<}2-\frac1\alpha,
  \qquad \alpha>1.
\]
We also establish sharpness of the universal pressure bound for polynomials in the shift locus.

The proof constructs polynomial Julia sets from configurations
of discs while controlling both harmonic measure and geometric
scales, using a discretization of logarithmic potentials.
\end{abstract}

\maketitle

\section{Introduction}

\subsection{Harmonic measure and its spectra}

It has been known since at least the 1970s that multifractal spectra of harmonic measure play an important role in geometric function theory and provide an important link between analytic and geometric properties of harmonic measure.  In the present paper we mostly refer to the formulation introduced by Makarov in \cite{mak99} although some of the results and underlying ideas appeared before that. 

In the paper we will work with the following setting. Let $\Omega$ be a domain of the form $\widehat\C\setminus K$, where $K$ is a non-polar compact set. By $\omega$ we denote the harmonic measure on the boundary of $\Omega$ with the pole at infinity. 

For simply connected domains, Makarov proved in \cite{mak85} that $\dim\omega=1$ and established a law of the iterated logarithm for its local behaviour. For arbitrary planar domains, Jones and Wolff proved $\dim\omega\le1$ \cite{jw}.

A finer description is given by the dimension spectrum
\[
 f^+(\alpha)=f_\omega^+(\alpha)=\dim\{z\in\partial\Omega:\alpha_\omega(z)\le\alpha\},
 \qquad
\alpha(z)= \alpha_\omega(z)=\liminf_{\delta\to0}
        \frac{\log\omega(B(z,\delta))}{\log\delta}.
\]
We also write $f_\omega(\alpha)$ for the dimension of the set where the full
limit exists and equals $\alpha$. In both definitions $\dim\varnothing=-\infty$.
The universal spectra are defined by taking suprema over all or all simply connected domains:
\[
 \Phi(\alpha)=\sup_\Omega f_\omega^+(\alpha),
 \qquad
 \Phi_{\rm sc}(\alpha)=\sup_{\Omega\text{ simply connected}}f_\omega^+(\alpha).
\]

Write
\[
  F(\alpha):=\Phi(\alpha+)
     =\lim_{\varepsilon\downarrow0}\Phi(\alpha+\varepsilon)
\]
for the right-regularized universal spectrum, corresponding to the
regularization used by Makarov \cite{mak99}. By monotonicity,
$F=\Phi$ wherever $\Phi$ is continuous.

Beyond $\Phi_{\rm sc}$ one can introduce other similar spectra by taking the supremum over other classes of domains. 
It is believed that for every sufficiently rich class of regular fractals
the corresponding spectrum coincides with the universal one, and this is
known in several cases: snowflakes and conformal snowflakes give $\Phi_{\rm sc}$ \cite{cj,mak99,bssnowflakes},
and conformal Cantor sets give $\Phi$ \cite{mak99}.

In this paper, we are studying the \emph{polynomial conformal Cantor sets}, that is, Julia sets of polynomials in the shift locus. The \emph{shift locus} consists of polynomials of degree at least two whose critical points all escape to infinity. In the quadratic case, these are exactly polynomials $z^2+c$ with $c$ outside of the Mandelbrot set. It is well known that for polynomials from the shift locus, their Julia sets are totally disconnected and conformally self-similar. They are a special case of conformal Cantor sets mentioned above. 

In \cite[Theorem A]{bms} Binder, Makarov and Smirnov proved that  
$f_{\omega_P}(\alpha)\le\Phi_{\rm sc}(\alpha)$ for $\alpha\ge1$, where $\omega_P$ is the harmonic measure at infinity for the basin of infinity of polynomial $P$ in the shift locus. They have also conjectured that the fractal approximation holds for this class of domains. Our main result is the proof of this conjecture.

\begin{maintheorem}\label{thm:main}
The universal dimension spectrum $\Phi$ is concave, and hence continuous,
on $(0,\infty)$, and
\[
 \Phi(\alpha)=\sup\{f_{\omega_P}^+(\alpha):
                  P\text{ a polynomial in the shift locus}\}
 \qquad(\alpha>0).
\]
Moreover, $\Phi=F$. The equality also holds when the cumulative
spectrum is replaced by the exact dimension spectrum:
\begin{equation}\label{eq:exact-spectrum}
  \Phi(\alpha)
  =\sup\{f_{\omega_P}(\alpha):
              P\text{ a polynomial in the shift locus}\}
  \qquad(\alpha>0).
\end{equation}

\end{maintheorem}

The result of \cite{bms} combined with Theorem \ref{thm:main} gives 
\begin{maincorollary}\label{cor:simply-connected}
For every $\alpha\ge1$, $\Phi(\alpha)=\Phi_{\rm sc}(\alpha)$.
\end{maincorollary}

 For $\alpha<1$ the equality fails \cite[p.~345]{bms}: $\Phi(\alpha)=\alpha$, whereas
$\Phi_{\rm sc}(\alpha)\le\alpha-c(\alpha-1)^2$ for some $c>0$ \cite[(1.3)]{bms}, and $\Phi_{\rm sc}=-\infty$ on $(0,1/2)$ by Beurling's estimate.

\begin{maincorollary}\label{cor:upper-bound}
For harmonic measure $\omega$ of any planar domain,
$$
  \dim\{\alpha_\omega\le\alpha\}\le2-\frac1\alpha
  \qquad(\alpha\ge1).
$$
In particular,
$$
  \dim\{\alpha_\omega\le\alpha\}
  \le\alpha-\tfrac12(\alpha-1)^2
  \qquad(1\le\alpha\le2).
$$

For $\alpha>1$ we have $\Phi(\alpha)<2-1/\alpha$, so both inequalities are strict.
\end{maincorollary}

The bound $2-1/\alpha$ is the value of $\Phi_{\rm sc}$ that
Kraetzer's conjecture $B(t)=t^2/4$, $|t|\le2$ \cite{kraetzer}, would give.
The second inequality confirms the conjecture
$\Phi(\alpha)\le\alpha-c(\alpha-1)^2$, $1\le\alpha\le2$, of
\cite[(1.5)]{bms} with $c=\tfrac12$. With an unspecified $c>0$ it follows
from Corollary~\ref{cor:simply-connected} and \cite[(1.3)]{bms} alone,
without \cite{bips}.

Finally, there is a range of quantities that are closely related to the dimension spectrum and, under various assumptions, there are formulas relating them to the dimension spectra. 

In the simply connected case, we have the \emph{(universal) integral means spectrum}
\[
\beta_\Omega(t)=\limsup_{r\to 1}\frac{\log\int_{|z|=r}|\phi'(z)|^t|dz|}{|\log(1-r)|}, \qquad B(t)=B_{\rm sc}(t)=\sup_{\Omega}\beta_\Omega(t),
\]
where $\phi:\mathbb{D}\to \Omega$ is a bounded conformal map and the supremum is over all bounded simply connected domains.
Note that $B$ is the spectrum of \emph{bounded} maps (denoted
$B_b$ in \cite{bips}); the corresponding spectrum of unbounded univalent
maps is larger for $t>6-4\sqrt2$.

For a polynomial $P$ of degree $d\ge2$, we define $\Omega_P=\{z:P^n(z)\to\infty\}$ to be the basin  of attraction to infinity. The \emph{normalized pressure} of $P$ is defined by
\[
 \mathcal P_P(t)=\lim_{n\to\infty}\frac1n
       \log_d\sum_{z\in P^{-n}(z_0)}|(P^n)'(z)|^{-t},
\]
where $z_0\in\Omega_P$ is some point not in the orbit of any critical point. For $P$ in the shift locus it is well known that the limit exists and does not depend on the choice of $z_0$. This quantity has been extensively studied in the holomorphic dynamics literature. In particular, Binder, Makarov and Smirnov proved (see \cite[(1.12), (1.16)]{bms}) that for $P$ in the shift locus and $t\ge 0$
\begin{equation}\label{eq:pressure-upper}
 \mathcal P_P(t)\le\Pi(t):=B(t)-t+1,
\end{equation}

and
\begin{equation}\label{eq:pressure-spectrum}
 f_{\omega_P}(\alpha)=\inf_{t\ge0}\bigl[t+\alpha\mathcal P_P(t)\bigr]
 \qquad(\alpha\ge1),
\end{equation} 
see \cite[Lemma~1]{bms}. Moreover, for these polynomials,
$f_{\omega_P}^+(\alpha)=\sup_{\alpha'\le\alpha}f_{\omega_P}(\alpha')$
\cite[last line of p.~345]{bms}.

The universal dimension spectrum for simply connected
domains is related to the integral means spectrum by
Makarov's formula \cite[Theorems~4.1--4.2]{mak99} (see also \cite[Lemma~3]{bms}):
\begin{equation}\label{eq:simply-connected-spectrum}
    \Phi_{\rm sc}(\alpha)
    =\inf_{t\ge0}\bigl[t+\alpha\Pi(t)\bigr],
    \qquad \alpha\ge1.
\end{equation}

The function $\Pi(t)$ is also known as the universal packing spectrum. 
Usually, it is defined in terms of the harmonic measure, and Makarov
proved that it equals $B(t)-t+1$ \cite[Theorem~4.2]{mak99}; we take this as the definition.

\begin{maincorollary}\label{cor:pressure}
For $t\ge0$,
\[
 \sup\{\mathcal P_P(t):P\text{ in the shift locus}\}
 =B(t)-t+1=\Pi(t)=\sup_{\alpha>0}\frac{\Phi(\alpha)-t}{\alpha}.
\]
\end{maincorollary}

\subsection{Historical remark}
As mentioned before, fractal approximation goes back to \cite{cj}, where it was formulated for $t=1$ and quadratic Julia sets were used in numerical experiments. 
The idea of this paper is rooted in the work on Littlewood's problem
\cite{bslittlewood}, where the connection between polynomials and harmonic
measure was used; the idea of approximating the
Green function by the logarithm of a polynomial is much older.
Corollary~\ref{cor:simply-connected} was first announced by Binder
and Jones in 2003. Jones's account \cite[pp.~77--78]{jones} outlines the
two steps followed here: approximate by Julia sets of polynomials in the
shift locus, then apply \cite[Theorem~A]{bms}. The present paper supplies a full
proof, including the quantitative construction of the approximating
polynomials. 

Degrees of polynomials in our construction tend to infinity. Whether bounded degree suffices, particularly degree two as conjectured by Jones \cite[p.~79]{jones}
(see also \cite[\S2.3, p.~50]{bs}), remains open.

\subsection{Ideas of the proof}

We start with Makarov's bound \cite[(5.2)]{mak99} for the dimension spectrum in terms of disc configurations. We give its proof in the Appendix using the replacement method of Jones and Wolff \cite{jw}. Our goal is to construct polynomial Julia sets that approximate these sets and their harmonic measures. The essential difficulty is to preserve both the masses and the geometric scales: approximation
of the sets alone would not suffice.

Our construction discretizes the logarithmic potential of harmonic
measure. The resulting sum of logarithms is the logarithm of the modulus of a
polynomial, whose zeros are the discretization points. To choose these
points, we first pass to Green level curves surrounding the discs.
The flux through each boundary circle is proportional to its harmonic
mass, which controls the local growth of the Green function. This allows us to control the critical points of the corresponding polynomial.

The discretization must control both the potential and its gradient.
We first assign integer numbers of zeros to the components by rounding
along a dyadic tree, starting at the smallest squares. In each square we keep the
total mass and its first moment fixed and leave at most three of its numbers of
zeros undecided, to be settled in larger squares. This controls the sum of the rounding errors.
Within each component, we divide the
level curve into arcs of equal harmonic mass and place zeros at their
\emph{barycentres}. This cancels the first-order error in approximating the
logarithmic potential. Together, these two cancellations control the
polynomial's level curves and its derivative. 
Finally, polynomials built from two different configurations can be
composed. Under composition the degrees multiply and the logarithms of
the contraction rates add, so the bounds for local dimensions and for
the dimension of the Julia set are weighted averages of those for the
two configurations. Varying the numbers of iterates of each factor
gives the concavity of the spectrum.

\subsection*{Acknowledgements}
We thank our colleagues for encouraging us to write this work down,
in particular K.~Astala, N.~Makarov and S.~Rohde.

\subsection*{Use of AI tools}
During the preparation of this paper the authors used Claude (Anthropic) and ChatGPT (OpenAI)
to double-check the proofs step by step, to verify the cited results, 
and to propose revisions of the exposition. Every suggestion was checked by the authors, who take
full responsibility for the content of the paper.

\section{Disc configurations}

In this section we summarise some older results about the fractal approximation and the harmonic measure that we will need later on. 

Following  \cite{mak99,jw} we start by defining the class of domains that we will be working with. For $0<\beta$ and small $\delta>0$, a \emph{disc configuration} is a compact $E=\cup\Delta_k$ such that $\Delta_k=\bar{B}(z_k,\delta)\subset \tfrac12\D$ such that all discs are well-separated
\[
  |z_j-z_k|\ge M_0\delta\quad(j\ne k),\qquad M_0=10
\]
and the harmonic measure from infinity  of each disc in $\Omega=\hat{\C}\setminus E$ is at least $\delta^\beta$. The corresponding domain $\Omega$ is a \emph{disc domain.} The particular value of $M_0$ is irrelevant, but it is important that it will remain fixed throughout all constructions. 

Let $N_\beta(\delta)$ be the maximal number of discs in a disc configuration.
Put
\[
  \lambda(\beta)=\limsup_{\delta\to0}
       \frac{\log N_\beta(\delta)}{\log(1/\delta)},
  \qquad
  \Lambda(\beta)=\lim_{\eta\downarrow0}\lambda(\beta+\eta).
\]
Both functions are non-decreasing, $\Lambda$ is right-continuous, and
\[
  \lambda(\beta)\le\Lambda(\beta)\le\min\{\beta,2\},
  \qquad \lambda(\beta)\ge\min\{\beta,1\}.
\]
For the last inequality, when $0<\beta<1$ and $\delta$ is small, place
$N=\lfloor\delta^{-\beta}\rfloor$ discs of radius $\delta$ at the points
$\tfrac14 e^{2\pi i k/N}$. Their centres are at distance comparable to
$\delta^\beta$, hence $M_0\delta$-separated for small $\delta$, and, by symmetry, each has
harmonic measure $1/N\ge\delta^\beta$. The case $\beta\ge1$ follows by
monotonicity. 

The fixed separation constant $M_0>2$ does not affect
$\lambda(\beta)$. Indeed, planar packing allows us to select from any
family of disjoint radius-$\delta$ discs a subfamily with
$M_0\delta$-separated centres containing at least a fixed proportion
of the discs. Removing the other discs cannot decrease the harmonic
masses of those retained. Thus the maximal counts for any two fixed
separation constants differ by at most a constant factor, which
does not affect their logarithmic growth rate.

Our notations and scaling differ slightly from those used in \cite[\S5]{mak99}, where the discs lie in $\D$ and our function $\Lambda$ is denoted by $\Phi$.

The following bound is essentially Equation (5.2) in \cite{mak99} which is a part of Theorem 5.1 therein which states the fractal approximation by Cantor sets. Makarov's proof is heavily based on \cite{jw}. The proof is outlined in the original paper. We present it for the sake of completeness in the Appendix. 

\begin{lemma}[{\cite[(5.2)]{mak99}}]\label{lem:counting}
For every domain $\Omega$ and all $\alpha,\eta>0$,
\[
  \dim\{\alpha_\omega\le\alpha\}\le\lambda(\alpha+2\eta).
\]
Consequently, $\Phi\le F\le\Lambda$.
\end{lemma}

\section{From disc configurations to polynomials and their dynamics}
\label{sec:polynomial-construction}

\subsection{Strategy}

Let us fix $\alpha$ and $\beta \in (0,\alpha]$ and consider a disc configuration $E=\bigcup_j\Delta_j$. The discs have radius $\delta$ and harmonic masses $\omega_j$. We assume that $\omega_j\ge\delta^\beta$.
Our aim is to construct a polynomial of degree $d$ with approximately
$d\omega_j$ inverse branches near each disc, having contraction
factors comparable to $\delta/(d\omega_j)$. These are the quantities
that will preserve the spectrum. All the inverse branches will be
defined on $B(0,2)$ and take values in $\D$.

\textbf{Step 1: Choose regular level curves.}
Let $G=G_E$ be the Green function with pole at infinity.
Near $\Delta_j$, its outward derivative is comparable to
$\omega_j/\delta$. Lemma~\ref{lem:green} shows that these estimates
hold in disjoint collars of fixed relative width. Outside the collars,
$G$ is bounded below by $b_0\min_j\omega_j$, for an absolute
$b_0>0$. Below this height there are no critical points, and each
level consists of one smooth curve around each disc.
This gives a common range of regular levels even when the masses
$\omega_j$ are very different.

Choose $s=(b_0/4)\delta^\beta$, and let $\Gamma_j$ be the curve
$G=s/2$ surrounding $\Delta_j$. Write $\Gamma=\bigcup_j\Gamma_j$,
and let $\mu$ be harmonic measure at infinity for the exterior of
these curves. The Green function of the new domain is $G-s/2$, so
\[
 d\mu(\zeta)=\frac1{2\pi}|\nabla G(\zeta)|\,|d\zeta|
  \quad(\zeta\in\Gamma),
\]
conservation of flux gives $\mu(\Gamma_j)=\omega_j$, and the original Green function is represented outside $\Gamma$ (that is, where $G>s/2$) by
\begin{equation}\label{eq:potential-representation}
  G(y)+\log\operatorname{cap}E
       =\int_\Gamma\log|y-\zeta|\,d\mu(\zeta)
       \qquad(y: G(y)>s/2).
\end{equation}

By Lemma~\ref{lem:green}, therefore,
\[
  \frac{d\mu}{|d\zeta|}\asymp\frac{\omega_j}{\delta}
  \qquad(\zeta\in\Gamma_j).
\]

\textbf{Step 2: Decide how many zeros to place near each curve.}
Put
\[
  T=\log(1/\delta),\qquad
  d=\lceil T^4 \delta^{-\beta}\rceil.
\]
This gives $d\omega_j\ge T^4$ for every component. We seek integers
$d_j$ close to $d\omega_j$, whose sum is $d$. The difficulty is that
rounding each mass separately can produce a large total error in the
potential, even though each individual error is small. The exponent $4$ is chosen for convenience. 
Any exponent larger than $2$ would do, with obvious changes: it is
used only to make the errors of order $T^2$ below small compared with
$ds$ and with $d\omega_j$.

In Lemma~\ref{lem:rounding} we start from the real numbers
$x_j=d\omega_j$ and change them one square at a time, keeping each $x_j$
between $\lfloor d\omega_j\rfloor$ and $\lceil d\omega_j\rceil$. We work upwards through the dyadic squares
containing the disc centres. In each square we preserve the total $\sum x_j$
and the first moment $\sum x_jb_j$, where $b_j$ is the barycentre of
the harmonic measure on $\Gamma_j$ and the sums are over the centres in
the square. When a square has been
processed, all the numbers $x_j$ with centres in it are integers, except
for at most three, which are adjusted further in the larger squares. A
final rounding at the root turns these into integers as well, and the
resulting integers are the $d_j$. The accumulated changes give errors of
order $T^2$ in the potential and in $\delta$ times its gradient.

\textbf{Step 3: Replace the measure by zeros.}
Divide each $\Gamma_j$ into $d_j$ consecutive arcs $I_{jk}$ of equal
$\mu$-mass, and use their harmonic-measure barycentres as zeros:
\begin{equation}
\label{eq:polynomial-Q}
  \zeta_{jk}=\frac{d_j}{\omega_j}
                 \int_{I_{jk}}\zeta\,d\mu(\zeta),\qquad
  Q(y)=e^{-d(s+\log\operatorname{cap}E)}
                 \prod_{j,k}(y-\zeta_{jk}).
\end{equation}
The normalization is chosen so that
$\log|Q|$ approximates $d(G-s)$.
Replacing an arc by its barycentre preserves its first moment, so the
linear term in the error cancels. Moreover, the arcs have length
comparable to $\delta/d_j$, whereas the distance from $\Gamma_j$
to level $s$ is comparable to $s\delta/\omega_j$. The latter is
larger by a factor comparable to $ds\asymp T^4$.
Thus the zeros are sufficiently finely spaced for this quadratic
cancellation to control both the potential and its gradient.
Separation of the discs controls the sum of the errors from the
other curves.

Combining this estimate with the rounding lemma,
Lemma~\ref{lem:dipole-sum} gives, on a band around level $s$ near
each disc,
\[
  \log|Q|=d(G-s)+\mathcal R,\qquad
  |\mathcal R|=O(T^2),\qquad
  |\nabla\mathcal R|=O\!\left(T^{-2}\frac{d\omega_j}{\delta}\right).
\]
These are the two estimates needed for the construction. The potential
error is small compared with $ds\asymp T^4$, so it locates the
required level curves of $|Q|$. The gradient error is small compared
with $d\omega_j/\delta$, so it preserves the outward increase and
controls the derivative of the polynomial.

\textbf{Step 4: Obtain the inverse branches.}
Consider the polynomial $p$ which is $Q$ shifted by a constant. We set
\[
  p=a+Q,\qquad a=10,\qquad
  A=\{w\in\C:4\le|w-a|\le20\}.
\]
Then, by construction, $p^{-1}(A)=\{4\le|Q|\le20\}$.
The particular constants are inessential: $A$ contains $B(0,2)$. The Green-function estimates make its preimage a union
of disjoint annuli surrounding the discs.

The potential estimate places one such annulus around each original
disc, and the gradient estimate makes it an unramified covering of
$A$. Its degree is $d_j$, the number of enclosed zeros, and
$|p'|\asymp d_j/\delta$ there. The hole in $A$ excludes the small
values of $Q$, where branching may occur, and lets the $d_j$ sheets
belonging to one disc remain in a single connected covering.

The translation places the hole away from the configuration and makes
$B(0,2)$ lie inside $A$. Restricting the coverings to this disc gives
the desired single-valued inverse branches, with images in $\D$.
There are no critical values in $A$, and outside $A$ the polynomial
grows rapidly. Hence every critical value escapes. Lemma~\ref{lem:annuli} proves these conclusions,
including a common escape estimate that will allow polynomials
constructed from different configurations to be composed.

\subsection{Estimates and proofs}

We keep the configuration and the choices $s,T,d,\Gamma,\mu$
made above. The parameter $\delta$ is sufficiently small depending
on $\alpha$; all estimates are uniform over $\beta\in(0,\alpha]$
and the configuration. We extend $G$ by zero on $E$. Recall that $z_j$ denotes the centre of the disc $\Delta_j$.

\subsubsection{Step 1: Green's function bounds}
\begin{lemma}[Green level curves]\label{lem:green}
There are absolute constants $\kappa_0,b_0\in(0,1/10)$ and $c,C>0$ such that
\begin{enumerate}
\item
Inside the annuli
$N_j=\{\delta\le |z-z_j|\le(1+\kappa_0)\delta\}$  we have
\[
  c\frac{\omega_j}{\delta}\le\partial_rG
     \le|\nabla G|\le C\frac{\omega_j}{\delta},
\]
where $\partial_r$ denotes the radial derivative relative to $z_j$.  Outside these annuli and $E$, $G\ge \ell:= b_0\min_j\omega_j$. Consequently, all critical levels of $G$ are above $\ell$.  

\item 
For $0<\sigma<\ell$, the sublevel set
$\{G<\sigma\}$ is a disjoint union of Jordan domains
$D_j(\sigma)\supset\Delta_j$. Their boundaries $\Gamma_j(\sigma)$
are smooth radial graphs in $N_j$. For
$0<\sigma<\tau<\ell$, $y\in\C$ and $\rho>0$ they satisfy
\[
  \mathcal H^1\bigl(\Gamma_j(\sigma)\cap B(y,\rho)\bigr)\le C\rho,
  \qquad
  \dist\bigl(\Gamma_j(\sigma),\Gamma_j(\tau)\bigr)
     \ge\frac{c(\tau-\sigma)\delta}{\omega_j}.
\]
\end{enumerate}
\end{lemma}

\begin{proof}
\emph{(i)}
Fix $j$ and rescale by setting
$u(\zeta)=G(z_j+\delta\zeta)/\omega_j$.
This is positive and harmonic on $1<|\zeta|<9$ and vanishes on
$|\zeta|=1$. The flux identity
$\int_{\partial\Delta_j}\partial_rG\,ds=2\pi\omega_j$ shows that
the mean of $u$ over the circle $|\zeta|=R$ is $\log R$ for $1\le R<9$. By Harnack's inequality the values of $u$ on
$|\zeta|=4$ are comparable to their mean value and the comparison with $\log|\zeta|$ on the annulus $1\le |\zeta|\le 4$  gives
\[
  c\log|\zeta|\le u(\zeta)\le C\log|\zeta|
  \qquad(1\le|\zeta|\le4).
\]

By Schwarz reflection, $u$ can be extended harmonically to $1/9< |\zeta|< 9$, and $|u|\le C$ on $1/4\le|\zeta|\le4$ by the bounds above. Interior estimates give $|\nabla u|+|D^2u|\le C$ on $1/2\le|\zeta|\le2$.
On the other hand, the lower bound $u(\zeta)\ge c\log|\zeta|$
implies
\[
  \partial_Ru(e^{i\theta})
  =\lim_{R\downarrow1}\frac{u(Re^{i\theta})}{R-1}
  \ge c.
\]
The bound on the second derivatives then gives
$\partial_Ru\ge c/2$ throughout
$1\le R\le1+\kappa_0$, for a sufficiently small absolute
$\kappa_0>0$. Rescaling proves the derivative estimates for $G$.

On the outer boundary of $N_j$, integration gives $G\ge c\omega_j$.
The minimum principle outside the union of all annuli 
proves the lower bound there. This allows us to choose the corresponding $b_0$ and $\ell$.

\emph{(ii)}  Every level below $\ell$ lies in the disjoint
annuli. Since $\partial_rG>0$ there, each such level is a
smooth radial graph $r=R_j(\theta)$. Differentiating
$G(z_j+R_j(\theta)e^{i\theta})=\sigma$ gives
\[
  R_j'(\theta)=-\frac{\partial_\theta G}{\partial_rG},
\]
so the gradient estimates imply $|R_j'|\le C\delta$.
Consequently, the parametrization
$\gamma(\theta)=z_j+R_j(\theta)e^{i\theta}$ satisfies
\[
  |\gamma'(\theta)|\le C\delta,\qquad
  |\gamma(\theta)-\gamma(\varphi)|
     \ge\delta|e^{i\theta}-e^{i\varphi}|.
\]
Thus the part of the curve contained in a ball of radius
$\rho\le\delta$ corresponds to an angular interval of length
$O(\rho/\delta)$ and has length $O(\rho)$. For
$\rho>\delta$, the same bound follows from the total length
$O(\delta)$.

Finally, $G$ vanishes on $\Delta_j$, is continuous, and satisfies
$|\nabla G|\le C\omega_j/\delta$ in the annulus by (i). Integrating along
line segments, which cross $\partial\Delta_j$ at most twice, shows that
$G$ is $C\omega_j/\delta$-Lipschitz on the convex disc
$B(z_j,(1+\kappa_0)\delta)$. For $z$ on the level $\sigma$ and $w$ on the
level $\tau$ this gives $\tau-\sigma\le C(\omega_j/\delta)|z-w|$, which
is the last estimate.
\end{proof}

\subsubsection{Step 2:  Decide local degrees }

Recall that $T=\log(1/\delta)$, $d=\lceil T^4\delta^{-\beta}\rceil$ and $\mu$ is the harmonic measure on $\Gamma$ from Step~1. We also introduce the notation
\[
S=\{y:3s/4\le G(y)\le 2s\}
  =\bigcup_j S_j,
\]
where $S_j$ is the band surrounding the $j$th disc.
By Lemma~\ref{lem:green} and the choice of $s$, each $S_j$ lies
in the corresponding annulus $N_j$.

\begin{lemma}[Rounding the component masses]\label{lem:rounding}
For sufficiently small $\delta$ and, correspondingly, sufficiently large $T$, one can choose positive integers $d_j$ with
\begin{equation}\label{eq:degree-rounding}
  \sum_j d_j=d,\qquad |d_j-d\omega_j|<1,
\end{equation}
such that the error
$$
  \mathcal R_{\mathrm{mono}}(y)=
  \sum_j\left(\frac{d_j}{\omega_j}-d\right)
           \int_{\Gamma_j}\log|y-\zeta|\,d\mu(\zeta)
$$
satisfies
$$
  \sup_{y\in S}\bigl(|\mathcal R_{\mathrm{mono}}(y)|
                      +\delta|\nabla\mathcal R_{\mathrm{mono}}(y)|\bigr)
       \le C_\alpha T^2 .
$$
\end{lemma}

\begin{proof}
\emph{Idea.} Write $\nu_j=\mu|_{\Gamma_j}/\omega_j$ for the normalized
measure on $\Gamma_j$, $b_j=\int\zeta\,d\nu_j(\zeta)$ for its barycentre, and
$u_j(y)=\int\log|y-\zeta|\,d\nu_j(\zeta)$ for its potential. Then
\[
  \mathcal R_{\mathrm{mono}}=\sum_j(d_j-d\omega_j)\,u_j .
\]
Rounding each $d\omega_j$ separately would give up to $\delta^{-2}$ errors
of size one, which need not cancel. Instead we round in the dyadic squares,
from the smallest to the largest, so that the changes made in each square
have total zero and first moment zero. Far away from the square such changes contribute only second-order terms to the logarithmic potential.

\emph{Step 1: the rounding.} We work with the vector $x=(x_j)$, which
starts at $x_j=d\omega_j$, keeping each $x_j$ in the interval
$I_j=[\lfloor d\omega_j\rfloor,\lceil d\omega_j\rceil]$. Once $x_j$ is an
integer, it is never changed again.
Subdivide $[-1,1)^2$ into dyadic squares down to side length in
$[\delta,2\delta)$; each smallest square contains at most one centre.
We process the squares from the smallest to the largest.
In a square $Q$, call $x_j$ \emph{free} if $z_j\in Q$ and $x_j$ is not an
integer. We replace the free $x_j$ by values in their intervals so that
\begin{equation}\label{eq:round-sums}
   \sum_{z_j\in Q}x_j\quad\text{and}\quad\sum_{z_j\in Q}x_jb_j
   \qquad\text{do not change},
\end{equation}
and so that at most three of them remain non-integers. This is
possible: the admissible values of the free coordinates form a nonempty
compact convex polytope, cut out of a box by the three real linear
conditions \eqref{eq:round-sums}, and we take any vertex of it. At a
vertex at most three free coordinates lie in the interiors of their
intervals, since four or more would allow a nonzero change preserving
\eqref{eq:round-sums} in both directions.

Consequently, each square hands at most three non-integers to its
parent, so at most twelve coordinates are free in any square. Let
$e_{Qj}$ be the change of $x_j$ while $Q$ is processed. Each $x_j$ stays
in an interval of length one, and coordinates with $z_j\notin Q$ are
untouched, so
\begin{equation}\label{eq:round-moments}
  \sum_j |e_{Qj}|\le12,\qquad \sum_j e_{Qj}=0,\qquad
  \sum_j e_{Qj}b_j=0.
\end{equation}
After the root square $[-1,1)^2$ has been processed, at most three
non-integers remain. Put $m=\sum_j(x_j-\lfloor x_j\rfloor)$; since
$\sum_jx_j=d$ throughout, $m$ is an integer, and $m\le2$. We round $m$ of them up and the others down, changing at most
three coordinates by less than one each. The resulting integers $d_j$
satisfy \eqref{eq:degree-rounding}, and they are positive because
$d\omega_j\ge T^4$.

\emph{Step 2: decomposition of the error.} Since $d_j-d\omega_j$ is the
sum of the changes $e_{Qj}$ over all squares $Q$ plus the change at the
root,
\[
  \mathcal R_{\mathrm{mono}}(y)=\sum_Q\int\log|y-\zeta|\,d\sigma_Q(\zeta)
  +\sum_j e_{\mathrm{root},j}\,u_j(y),
  \qquad \sigma_Q=\sum_j e_{Qj}\nu_j ,
\]
where $e_{\mathrm{root},j}$ is the change in the final rounding. We
bound each term on $S$, together with $\delta$ times its gradient.

\emph{Step 3: one square.} First, on $S$,
\begin{equation}\label{eq:round-near}
  |u_j(y)|+\delta|\nabla u_j(y)|\le C_\alpha T.
\end{equation}
Indeed, by Lemma~\ref{lem:green}(ii) the levels $G=3s/4$ and $G=s/2$
are separated in $N_j$ by at least $cs\delta/\omega_j\ge c\delta^{1+\alpha}$,
and the other curves are at distance at least $c\delta$ from $S_j$. All
curves and $S$ lie in a fixed disc, which gives the bound for $u_j$. For
the gradient, $|\nabla u_j(y)|\le\int|y-\zeta|^{-1}\,d\nu_j(\zeta)$,
since $|\nabla_y\log|y-\zeta||=|y-\zeta|^{-1}$. The density bound $d\nu_j/d\mathcal H^1\le C/\delta$ and the
local length bound give $\nu_j(B(y,t))\le Ct/\delta$. In the integral of
$|y-\zeta|^{-1}$, the part with $|y-\zeta|\ge\delta$ contributes at most
$1/\delta$, and each of the $O_\alpha(T)$ dyadic annuli between
$c\delta^{1+\alpha}$ and $\delta$ contributes at most $C/\delta$.

Now let $Q$ have side $\ell$ and centre $c_Q$. The measure $\sigma_Q$
is supported in $B(c_Q,3\ell)$, since $\Gamma_j\subset B(z_j,2\delta)$ and
$\ell\ge\delta$. Fix $y\in S$ and put $r=|y-c_Q|$.
\begin{itemize}
\item If $r<8\ell$ (a \emph{near} square), \eqref{eq:round-moments} and
\eqref{eq:round-near} bound the term of $Q$ and $\delta$ times its
gradient by $12C_\alpha T$.
\item If $r\ge8\ell$ (a \emph{far} square), expand $\log|y-\zeta|$ in
$\zeta$ around $c_Q$. By \eqref{eq:round-moments}, $\sigma_Q$ has total
mass zero and first moment zero, so the constant and linear terms
integrate to zero. The second derivatives in $\zeta$ of $\log|y-\zeta|$
and of its $y$-gradient are bounded by $C/r^2$ and $C/r^3$ near the
support, hence
\[
 \left|\int\log|y-\zeta|\,d\sigma_Q\right|\le C\frac{\ell^2}{r^2},
 \qquad
 \left|\int\nabla_y\log|y-\zeta|\,d\sigma_Q\right|
          \le C\frac{\ell^2}{r^3}.
\]
\end{itemize}

\emph{Step 4: summation.} Fix a generation, with squares of side
$\ell\ge\delta$. It has $O(1)$ near squares, contributing $O(C_\alpha T)$.
The number of far squares with $k\ell\le r<(k+1)\ell$ is $O(k)$, and each
contributes at most $C/k^2$, using $\delta\le\ell$ for the gradient term.
Summing over $8\le k\le C/\ell$ gives at most $C(1+T)$, since $\ell\ge\delta$.
So each generation contributes at most $C_\alpha T$. There are $O(T)$
generations, and the final rounding contributes at most $3C_\alpha T$ by
\eqref{eq:round-near}. Altogether
$|\mathcal R_{\mathrm{mono}}|+\delta|\nabla\mathcal R_{\mathrm{mono}}|
\le C_\alpha T^2$ on $S$.
\end{proof}

\subsubsection{Step 3: Polynomial and Green's function} 
\begin{lemma}[Polynomial approximation]
\label{lem:dipole-sum}
The polynomial $Q$ defined by \eqref{eq:polynomial-Q} has exactly $d_j$ zeros inside
the inner boundary of $S_j$, counted with multiplicity. The error term
\[
  \mathcal R=\log|Q|-d(G-s)
\]
is harmonic in a neighbourhood of $\{G\ge3s/4\}$, vanishes at
infinity, and  on $S_j$ satisfies
\[
  |\mathcal R|\le CT^2,
  \qquad |\nabla\mathcal R|
       \le CT^{-2}\frac{d\omega_j}{\delta}.
\]
Here $C$ depends only on $\alpha$. 
\end{lemma}

\begin{proof} We already know by Lemma \ref{lem:green}, that the density of $\mu$ with respect to the arclength on $\Gamma_j$ is comparable to $\omega_j/\delta$. Hence, on each $\Gamma_j$, the normalized measure $\mu/\omega_j$ is uniformly comparable to $|d\zeta|/\delta$, and each arc
$I_{jk}$ has length comparable to $\delta/d_j$. Its barycentre
$\zeta_{jk}$ lies in its convex hull and hence at distance at most
$C\delta/d_j$ from $\Gamma_j$. On the other hand, the Green-function
estimates give
\[
  \operatorname{dist}\bigl(\Gamma_j(s/2),\Gamma_j(5s/8)\bigr)
       \ge c\frac{s\delta}{\omega_j}.
\]
Since $d_j\asymp d\omega_j$ and $ds\asymp T^4$, the latter distance
is larger than $C\delta/d_j$ for sufficiently large $T$.
Thus all $d_j$ zeros assigned to $\Gamma_j$ lie inside
$\Gamma_j(5s/8)$. They are also inside the inner boundary
$\Gamma_j(3s/4)$ of $S_j$.

The potential representation gives
\[
  \mathcal R=\mathcal R_{\mathrm{mono}}+\mathcal R_{\mathrm{dip}},
  \qquad
  \mathcal R_{\mathrm{dip}}(y)
   =\sum_{j,k}\left[
     \log|y-\zeta_{jk}|-
     \frac{d_j}{\omega_j}\int_{I_{jk}}
                   \log|y-\zeta|\,d\mu(\zeta)\right].
\]
The rounding lemma already bounds $\mathcal R_{\mathrm{mono}}$
and its scaled gradient by $CT^2$ on $S$. We estimate the
second term using the cancellation supplied by the barycentres.

For any arc $I$ with barycentre $\zeta_I$, the linear term in the
Taylor expansion of $\log|y-\zeta|$ around $\zeta_I$ integrates
to zero. If $\operatorname{dist}(y,I)\ge3\operatorname{diam}I$,
the remaining error and its gradient are bounded by
\[
 C\frac{(\operatorname{diam}I)^2}{\operatorname{dist}(y,I)^2},
 \qquad
 C\frac{(\operatorname{diam}I)^2}{\operatorname{dist}(y,I)^3},
\]
respectively. These bounds apply to all arcs when $y\in S$:
for arcs on $\Gamma_j$ and $y\in S_j$ we have
$\operatorname{dist}(y,\Gamma_j)\ge cs\delta/\omega_j$,
while the other curves are separated from $y$ by a fixed
multiple of the distance between their centres. In both cases
the arc diameters are smaller by a factor tending to infinity
with $T$.

Fix $y\in S_j$ and put $r_j=\operatorname{dist}(y,\Gamma_j)$.
First consider the arcs of $\Gamma_j$. The local length bound
for this curve implies
\[
  \int_{\Gamma_j}|y-\zeta|^{-q}\,|d\zeta|
        \le Cr_j^{1-q}, \qquad q=2,3.
\]
Indeed, the portion of $\Gamma_j$ at distance at most $R$ from $y$
has length $O(R)$, so decomposing into dyadic distance ranges
gives a convergent geometric series for $q>1$.
Since each arc is much shorter than its distance from $y$, the
kernel denominators are comparable throughout the arc.
Every arc has diameter at most $C\delta/d_j$, so its squared
diameter is at most $C(\delta/d_j)$ times its length. Summing
the Taylor remainders over these arcs therefore gives
\[
  |\mathcal R_{\mathrm{dip},j}(y)|
       \le C\frac{\delta}{d_jr_j}
       \le \frac{C}{ds},
  \qquad
  |\nabla\mathcal R_{\mathrm{dip},j}(y)|
       \le C\frac{\delta}{d_jr_j^2}
       \le C\frac{d\omega_j}{\delta(ds)^2}.
\]
Here the subscript $j$ denotes only the contribution from
arcs of $\Gamma_j$.

For $k\ne j$, separation of the discs gives
$\operatorname{dist}(y,\Gamma_k)\ge c|z_j-z_k|$.
Moreover,
\[
  \sum_{I\subset\Gamma_k}(\operatorname{diam}I)^2
       \le C\frac{\delta^2}{d_k}
       \le C\frac{\delta^2}{T^4}.
\]
There are at most $C(R/\delta)^2$ disc centres at distance
between $R$ and $2R$ from $z_j$. Consequently, the total
contribution of the curves in that range is at most
$C/T^4$ for the potential and $C/(T^4R)$ for its gradient.
There are $O(T)$ such dyadic ranges, with $R\ge c\delta$, hence
\[
  |\mathcal R_{\mathrm{dip}}(y)|
      \le C\left(\frac1{ds}+\frac{T}{T^4}\right)
      \le CT^{-3},
\]
\[
  |\nabla\mathcal R_{\mathrm{dip}}(y)|
      \le C\left(\frac{d\omega_j}{\delta(ds)^2}
                       +\frac1{T^4\delta}\right)
      \le CT^{-4}\frac{d\omega_j}{\delta},
\]
where we used $ds\asymp T^4$ and $d\omega_j\ge T^4$.
Adding the rounding estimate and using
$T^2/\delta\le T^{-2}d\omega_j/\delta$ proves the
claimed bounds for $\mathcal R$ on $S_j$.

Finally, all zeros of $Q$ lie below level $5s/8$. Both
$\log|Q|$ and the potential $d(G-s)$ are harmonic above
that level, so their difference is harmonic there.
The normalization of the leading coefficient of $Q$ and
$G(y)=\log|y|-\log\operatorname{cap}E+o(1)$ show that
$\mathcal R(y)\to0$ as $y\to\infty$.
\end{proof}

\subsubsection{Step 4: Polynomial branches}
\begin{lemma}[Polynomial realization]\label{lem:annuli}
For sufficiently small $\delta$, the polynomial $p=a+Q$ and the
annulus $A$ defined above have the following properties.
\begin{enumerate}
\item
$p^{-1}(A)=\bigcup_jU_j\subset\D$, where the $U_j$ are disjoint
closed annular domains  surrounding the respective discs, with
$U_j\subset B(z_j,2\delta)$.
The map $p:U_j\to A$ is an unramified covering of degree $d_j$.
\item
On $U_j$,
\[
  C_1^{-1}\frac{d_j}{\delta}\le |p'|\le C_1\frac{d_j}{\delta},
\]
where $C_1$ is absolute.
\item
Every critical value of $p$ lies outside $A$, and
\[
  |p(x)-a|>2|x-a|+20\qquad(x\notin A).
\]
In particular, $p$ is in the shift locus and
$J(p)=\bigcap_{n\ge0}p^{-n}(A)\subset\D$.
\end{enumerate}
The smallness threshold is uniform over the configuration and
$\beta\in(0,\alpha]$.
\end{lemma}

\begin{proof}
Set $p=a+Q$. Recall $ds\asymp T^4$. The potential estimate first locates $p^{-1}(A)$.
On $\Gamma_j(3s/4)$, the function $\log|Q|$ is subharmonic and bounded by $-ds/4+C_\alpha T^2  <\log4$ for sufficiently large $T$. So the maximum principle gives $|Q|<4$ throughout $D_j(3s/4)$.
Outside level $2s$, where $G\ge 2s$ the minimum principle applied to $\mathcal R$,
including its value zero at infinity, gives
\begin{equation}\label{eq:escape-growth}
  \log|Q|\ge d(G-s)-C_\alpha T^2\ge\frac d2(G-s)\ge cT^4.
\end{equation}
In particular, for sufficiently large $T$, $|Q|>20$ there. Hence
$p^{-1}(A)=\{4\le|Q|\le20\}\subset S$.

The gradient estimate now describes these preimages. On $S_j$,
\[
  \partial_r\log|Q|
     =d\partial_rG+\partial_r\mathcal R
     \asymp\frac{d\omega_j}{\delta}>0.
\]
Thus each radius crosses $|Q|=4$ and $|Q|=20$ exactly once.
These curves bound an annulus $U_j$ around $\Delta_j$.
Since $|Q'|=|Q|\,|\nabla\log|Q||$ never vanishes there,
$p:U_j\to A$ is an unramified covering. The argument principle gives
its degree: the annulus surrounds precisely the $d_j$ zeros in
$D_j(3s/4)$. Moreover, $4\le|Q|\le20$ on $U_j$, so
\[
  |p'|=|Q|\,|\nabla\log|Q||\asymp\frac{d\omega_j}{\delta}
       \asymp\frac{d_j}{\delta}.
\]
The comparison constants are absolute once $T$ is sufficiently large
depending on $\alpha$. This proves (i) and (ii), and also shows that
every critical value lies outside $A$.

It remains to check escape. If $x\notin A$, then $|x|>6$.
Since $E\subset\tfrac12\D$, monotonicity gives
$G(x)\ge\log(2|x|)$. By \eqref{eq:escape-growth}, for large $T$,
\[
  |p(x)-a|\ge(2|x|)^{d/4}\ge4|x|^2>2|x-a|+20.
\]
Thus every point outside $A$ is sent beyond its outer boundary and
escapes. All critical values, and hence all critical points, escape.
Finally, $p^{-1}(A)\subset\D\subset A$, so the nonescaping set is
$\bigcap_{n\ge0}p^{-n}(A)$. Since $p$ is in the shift locus, this is
$J(p)$, proving (iii).
\end{proof}

\section{Spectra and compositions}

In this section we estimate the spectrum of harmonic measure for the
polynomials constructed above, and for compositions of
polynomials built from two different configurations. Lemma~\ref{lem:composition}
shows that, up to small errors, the local dimensions of harmonic measure on
the Julia set of such a composition are bounded above, and the dimension of
the Julia set is bounded below, by weighted averages of the corresponding
quantities for the two configurations. This is the main ingredient of the
proof of Theorem~\ref{thm:main}.

\begin{lemma}[Composition of two configurations]\label{lem:composition}

Fix $\alpha_*>0$. For $i=1,2$, let $E_i$ consist of $N_i$ discs of
radius $\delta_i=e^{-T_i}$, with the prescribed separation and all
harmonic measures at least $\delta_i^{\alpha_i}$, where $0<\alpha_i\le\alpha_*$.
For $\delta_i$ sufficiently small depending only on $\alpha_*$ (correspondingly, $T_i$ sufficiently large), one can choose
polynomials $p_i$, supplied by Lemma~\ref{lem:annuli} for suitable
subconfigurations of $E_i$, such that the following holds for all nonnegative
integers $k_1,k_2$ with $k_1+k_2>0$. Put
$q=p_1^{\circ k_1}\circ p_2^{\circ k_2}$ and $W=k_1T_1+k_2T_2$,
with the zeroth iterate understood as the identity. Then $q$ is in
the shift locus and
\begin{equation}\label{eq:two-configurations}
 \begin{aligned}
  \sup_{z\in J(q)}\alpha_{\omega_q}(z)
       &\le \frac{1}{W}\sum_{i=1}^2 k_i(\alpha_iT_i+C\log T_i),\\
  \dim J(q)&\ge \frac{1}{W}\sum_{i=1}^2 k_i(\log N_i-C\log T_i),
 \end{aligned}
\end{equation}
where $C$ depends only on $\alpha_*$.
\end{lemma}

The bound on local dimensions uses the largest derivative of the
inverse branches, and the lower bound on $\dim J(q)$ the smallest. To make
them comparable, we use only discs whose harmonic masses lie in one dyadic
band $[u,2u]$; the following removal procedure shows that this costs only a
factor $O(T)$ in their number.

\begin{proof}
First consider one configuration and omit its subscript. Start at
$u=\delta^\alpha$. At each round mark the discs of current harmonic
mass at most $2u$, remove them all, and double $u$. By the maximum principle, removing
discs only increases the masses of those retained. Thus at the
beginning of each round all current masses are at least $u$. After at
most $K=\lceil\alpha T/\log 2\rceil$ rounds every disc has been removed,
because $2^K\delta^\alpha\ge1$. Take the first round
with maximal removal count $m$, so $m\ge N/K$. Immediately before this
removal, all masses are at least $u$, and the $m$ discs about to be
removed have masses in $[u,2u]$.

Apply Lemma~\ref{lem:annuli} to the configuration remaining immediately
before this removal, with
$\beta=\log(1/u)/T\in(0,\alpha]$ and $d=\lceil T^4/u\rceil$.
In forming the polynomial, to fix a choice, start the equal-mass arcs on each level curve
at its intersection with the ray $z_j+[0,\infty)$ and go counterclockwise.
By \eqref{eq:degree-rounding}, $d_j\ge T^4-1$ on every disc and
$d_j\le 2T^4+3$ on the $m$ distinguished discs. The $d$ inverse
branches of $p$ are defined on $2\D=B(0,2)$, take values in $\D$,
and have disjoint images. Lemma~\ref{lem:annuli}(ii) gives
$$
    |h'|\le R=C_0\delta/T^4\quad\text{on every branch}.
$$
For each of the $m$ marked discs $\Delta_j$, choose one inverse branch
$h:2\D\to U_j$. On each
selected branch $|h'|\ge r=c_0\delta/T^4$ throughout $2\D$.
Here $c_0,C_0>0$ are absolute. Moreover,
$$
   \log d\le\alpha T+4\log T+\log2,\qquad
   \log m\ge\log N-O_{\alpha_*}(\log T).
$$

Now form $q$ from the two polynomials. For $a=10$ and
$A=\{4\le |w-a|\le20\}$, Lemma~\ref{lem:annuli}(iii) gives
$|p_i(x)-a|>2|x-a|+20$ on the complement of $A$.
Every factor therefore sends that complement into itself. A critical value of $q$
is an image of a critical value of one factor under the subsequent
factors. It lies outside $A$ and escapes under iteration of $q$.
Moreover $q^{-1}(A)\subset\D\subset A$, so every bounded orbit stays
in $\D$. The inverse branches of $q$ on $2\D$ are the compositions
of the factor branches. Their images are disjoint and their attractor
is $J(q)$, since $q$ is in the shift locus and the points with bounded
orbit are exactly the points in $\bigcap_{n\ge0}q^{-n}(\overline\D)$.

Put $D=\prod_i d_i^{k_i}$, $M=\prod_i m_i^{k_i}$,
$R=\prod_i R_i^{k_i}$ and $r=\prod_i r_i^{k_i}$, where $d_i=\deg p_i$.
For a word $w$ of length $n$ in the inverse branches of $q$, write
$h_w$ for their composition. The generation-$n$ cylinder
$J_w=h_w(J(q))=h_w(\D)\cap J(q)$ has diameter at most $2R^n$ by the
chain rule on $\D$. Taking the Laplacian of $G_q\circ q=DG_q$ gives
$q^*\omega_q=D\omega_q$, hence $\omega_q(J_w)=D^{-n}$.
Thus $\omega_q(B(z,2R^n))\ge D^{-n}$ for every $z\in J(q)$, and
$$
   \sup_{z\in J(q)}\alpha_{\omega_q}(z)\le\frac{\log D}{\log(1/R)}.
$$

For the lower bound, use only the $M$ compositions of selected
branches and let $\nu$ give each of their generation-$n$ cylinders
mass $M^{-n}$. These assignments are consistent and define a
probability measure on the selected limit set. If $z=h_w(x)$ is a
point of this set in cylinder $w$ of length $n$, then $x\in\D$ and
$|h_w'(x)|\ge r^n$. Since $B(x,1)\subset 2\D$, Koebe's quarter
theorem gives
$$
    B(z,r^n/4)\subset h_w(B(x,1))\subset h_w(2\D).
$$
The images of $2\D$ for different words of length $n$ are disjoint.
Hence $\nu(B(z,r^n/4))\le M^{-n}$. For
$r^{n+1}/4<\rho\le r^n/4$ this gives
$\nu(B(z,\rho))\le(4\rho/r)^\gamma$, where
$\gamma=\log M/\log(1/r)$. The mass distribution principle gives
$\dim J(q)\ge\gamma$.

Finally, write $H=\sum_i k_i\log T_i$ and $L=\sum_i k_i\log N_i$.
For sufficiently large $T_i$, the bounds above give
$$
 \log(1/R)\ge W,\qquad \log(1/r)\le W+C H,\qquad
 \log M\ge L-C H .
$$
Area gives $N_i\le\delta_i^{-2}$, so $L\le2W$ and
$(L-C H)/(W+C H)\ge L/W-3C H/W$. Combining these inequalities
with the bound for $\log D$ proves \eqref{eq:two-configurations}:
since \[\log D=\sum_i k_i\log d_i\le\sum_i k_i(\alpha_iT_i+4\log T_i+\log2),\] we have
\[
  \sup_{z\in J(q)}\alpha_{\omega_q}(z)\le\frac{\log D}{\log(1/R)}
  \le\frac1W\sum_i k_i(\alpha_iT_i+C\log T_i),
\]
and
\[
  \dim J(q)\ge\frac{\log M}{\log(1/r)}\ge\frac{L-CH}{W+CH}
  \ge\frac1W\sum_i k_i(\log N_i-3C\log T_i),
\]
after renaming the constant.
\end{proof}

\section{Proofs of the main results}

\begin{proof}[Proof of Theorem~\ref{thm:main}]
\emph{Concavity of $\Lambda$.}
Fix $a_1,a_2>0$, $0<\theta<1$, write $a=\theta a_1+(1-\theta)a_2$,
and let $0<\varepsilon<1$. At exponent $\alpha_i=a_i+\varepsilon$
we can choose configurations at arbitrarily large $T_i$ with
$$
   \frac{\log N_i}{T_i}\ge\Lambda(a_i)-\varepsilon.
$$
Indeed $\lambda(a_i+\varepsilon)\ge\Lambda(a_i)$ and $\lambda$ is
defined by a limsup. In Lemma~\ref{lem:composition} take
$\alpha_*=1+\max_i a_i$ and $T_i$ large enough that
$C\log T_i/T_i\le\varepsilon$. Choose positive integers $k_i$ with
$|\theta'-\theta|\le\varepsilon$, where $\theta'=k_1T_1/W$.
This is possible by density of the positive rationals $k_1/k_2$.
Since $0\le\Lambda\le2$, \eqref{eq:two-configurations} gives
$$
 \sup_{J(q)}\alpha_{\omega_q}\le a+(2+|a_1-a_2|)\varepsilon,\qquad
 \dim J(q)\ge\theta\Lambda(a_1)+(1-\theta)\Lambda(a_2)-4\varepsilon .
$$
Hence
$f^+_{\omega_q}\bigl(a+(2+|a_1-a_2|)\varepsilon\bigr)=\dim J(q)$. By Lemma~\ref{lem:counting} it
is bounded above by $\Lambda$ at that exponent. Letting
$\varepsilon\downarrow0$ and using right-continuity gives
$\Lambda(a)\ge\theta\Lambda(a_1)+(1-\theta)\Lambda(a_2)$.
Thus $\Lambda$ is concave and continuous on $(0,\infty)$.

\emph{Identification $\Phi=F=\Lambda$.}
Fix $\alpha>0$ and $0<2\varepsilon<\alpha$. Apply the one-factor
case of Lemma~\ref{lem:composition} at $\alpha-\varepsilon$, choosing
$T$ so that $\log N/T\ge\Lambda(\alpha-2\varepsilon)-\varepsilon$
and $C\log T/T\le\varepsilon$. Every point of $J(p)$ then has lower
local dimension at most $\alpha$ and
$f_{\omega_p}^+(\alpha)=\dim J(p)\ge\Lambda(\alpha-2\varepsilon)-2\varepsilon$.
Letting $\varepsilon\downarrow0$ and using continuity and
Lemma~\ref{lem:counting}, we conclude that
\[
  \Lambda(\alpha)
  \le\sup_P f_{\omega_P}^+(\alpha)
  \le\Phi(\alpha)\le F(\alpha)\le\Lambda(\alpha).
\]
Hence $\Phi=F=\Lambda$, proving concavity and the assertions
concerning the cumulative spectrum. Since $\lambda(\alpha)\ge\min\{\alpha,1\}$ and
$\Phi(\alpha)\le\alpha$, this also recovers
$\Phi(\alpha)=\alpha$ for $0<\alpha\le1$.

\emph{Exact spectrum, $\alpha\ge1$.}
Makarov's estimate \cite[Theorem~4.3]{mak99} is stated for his
right-regularized spectrum, so we first check that it coincides with $\Phi$.
For every $h>0$,
$$
  \Phi(\alpha)\le\sup_\Omega f_\omega^+(\alpha+)\le\Phi(\alpha+h).
$$
Thus by continuity $\Phi$ agrees with Makarov's regularized spectrum
\cite[(4.1)]{mak99}. By \cite[Theorem~4.3]{mak99}
(see also \cite[Theorem~A.3]{jm}), we have $\Phi(\alpha)<2$ for finite
$\alpha\ge1$, and $\Phi(\alpha)\to2$ as $\alpha\to\infty$.
Concavity and monotonicity therefore imply that $\Phi$ is strictly
increasing: a flat interval would force it to remain constant thereafter.

For $1\le\alpha\le\beta$, equation~\eqref{eq:pressure-spectrum} gives
\[
  f_{\omega_P}(\alpha)\ge\frac{\alpha}{\beta}f_{\omega_P}(\beta).
\]
Indeed, for every $t\ge0$,
\[
  t+\alpha\mathcal P_P(t)
  =\frac{\alpha}{\beta}\bigl(t+\beta\mathcal P_P(t)\bigr)
     +\left(1-\frac{\alpha}{\beta}\right)t
  \ge\frac{\alpha}{\beta}f_{\omega_P}(\beta).
\]
Given $a>\alpha\ge1$, strict increase, the cumulative equality, and
$f_{\omega_P}^+(a)=\sup_{\beta\le a}f_{\omega_P}(\beta)$ provide $P$
and $\beta\le a$ with $f_{\omega_P}(\beta)>\Phi(\alpha)$.
Necessarily $\beta>\alpha$, and hence
$f_{\omega_P}(\alpha)>(\alpha/a)\Phi(\alpha)$.
Letting $a\downarrow\alpha$ and using $f_{\omega_P}\le\Phi$ proves the
claim for $\alpha\ge1$.

\emph{Exact spectrum, $0<\alpha<1$.}
For $0<\alpha<1$, consider $P_c(z)=z^2+c$, $c<-2$.
Its harmonic measure $\omega_c$ is the measure of maximal entropy
$\log2$ on the expanding Julia set. By the entropy--Lyapunov formula
\cite{pu}, it is exact dimensional, with dimension
\[
  \kappa(c)=\frac{\log2}{\int\log|P_c'|\,d\omega_c}
           =\frac{\log2}{\log2+G_c(0)},
\]
where $G_c$ is the Green function of the basin of infinity. Here
$\int\log|z|\,d\omega_c(z)=G_c(0)$ by the monic normalization.
This dimension varies continuously from $1$ to $0$ as $c$ decreases
from $-2$ to $-\infty$. Indeed, $G_c(0)$ is continuous in $c$ and
vanishes at $c=-2$. For $c<-2$, $2G_c(0)=G_c(c)\ge\log(|c|/2)$,
since $|P_c(z)|\ge |z|^2/2$ for $|z|\ge|c|$.
Choose $c$ with $\kappa(c)=\alpha$. Exact dimensionality and the general
bound $f_\mu(\alpha)\le\alpha$ give
$f_{\omega_{P_c}}(\alpha)=\alpha=\Phi(\alpha)$.
\end{proof}

\begin{proof}[Proof of Corollary~\ref{cor:simply-connected}]
For $\alpha\ge1$, \eqref{eq:exact-spectrum} and \cite[Theorem~A]{bms}
give
$$
  \Phi(\alpha)=\sup_{P\text{ in the shift locus}} f_{\omega_P}(\alpha)
      \le\Phi_{\rm sc}(\alpha)\le\Phi(\alpha).
$$
\end{proof}

\begin{proof}[Proof of Corollary~\ref{cor:upper-bound}]
For $\alpha>1$, set $t=2(\alpha-1)/\alpha\in(0,2)$.
By Corollary~\ref{cor:simply-connected},
\eqref{eq:simply-connected-spectrum}, and the bound
$B(t)<t^2/4$ from \cite[v2, Theorem~1.1]{bips},
$$
  \Phi(\alpha)
  \le t+\alpha\bigl(1-t+B(t)\bigr)
  \mathrel{<} t+\alpha\left(1-t+\frac{t^2}{4}\right)
  =2-\frac1\alpha.
$$
At $\alpha=1$, use $\Phi(1)=1$.
The second bound follows from
$$
  2-\frac1\alpha
  =\alpha-\frac{(\alpha-1)^2}{\alpha}
  \le\alpha-\tfrac12(\alpha-1)^2
  \qquad(1\le\alpha\le2).
$$
\end{proof}

\begin{proof}[Proof of Corollary~\ref{cor:pressure}]
Fix $t\ge0$, with all suprema over polynomials taken over the
shift locus. Equations~\eqref{eq:pressure-upper},
\eqref{eq:pressure-spectrum}, and~\eqref{eq:exact-spectrum} give
$$
  \Pi(t)\ge\sup_P\mathcal P_P(t)
  \ge\sup_{\alpha\ge1}\frac{\Phi(\alpha)-t}{\alpha}.
$$
For $0\le t\le2$, the rightmost expression equals $\Pi(t)$ by
Corollary~\ref{cor:simply-connected} and Makarov's duality
\cite[Theorems~4.1--4.2]{mak99}.
For $t\ge2$, $B(t)=t-1$ \cite[\S4]{mak99}, so $\Pi(t)=0$.
Since $0\le\Phi(\alpha)\le2$, the quotient on the right tends to zero
as $\alpha\to\infty$, giving equality as well.

Finally, $\Phi(\alpha)=\alpha$ for $0<\alpha\le1$, so
$$
  \frac{\Phi(\alpha)-t}{\alpha}
  =1-\frac t\alpha\le1-t=\Phi(1)-t
  \qquad(0<\alpha<1).
$$
Thus the supremum is unchanged when $\alpha\ge1$ is replaced
by $\alpha>0$.
\end{proof}

\section{Appendix}

The upper bound below is due to Makarov \cite[\S5]{mak99}, who outlined
its proof using the Main Lemma of Jones--Wolff \cite{jw}. We give the
details. Throughout this section, harmonic measure is evaluated at
$\infty$, in the component of $\infty$ of the complement of the indicated
compact set.

\subsection{Tools}

If $\Omega\subset\Omega'$ are domains containing $\infty$, the maximum
principle (Carleman's principle) gives
\begin{equation}\label{eq:carleman}
  \omega(e;\Omega)\le \omega(e;\Omega')
  \qquad\text{for Borel }e\subset\partial\Omega\cap\partial\Omega'.
\end{equation}

\begin{lemma}[Jones--Wolff {\cite[\S1, Lemmas~1.1--1.3]{jw}}]
\label{lem:replacement}
For every $0<\varepsilon\le\tfrac12$, there are
$R=R(\varepsilon)\ge2$ and $c_0=c_0(\varepsilon)\in(0,1)$ with the
following property. Let $K\subset\C$ be compact and let $\Omega$ be the
component of $\infty$ of $\widehat{\C}\setminus K$. Let $Q$ be a closed
square of side $\ell$, with sides parallel to the axes, and let $RQ$ be
its concentric dilate of side $R\ell$. Suppose that
$RQ\setminus Q\subset\Omega$ and that $E=K\cap Q$ has positive
capacity. Let $B$ be the closed disc centred at the centre of $Q$, of
radius
\[
  r(B)=\tfrac12\operatorname{cap}(E)^{1+\varepsilon}\ell^{-\varepsilon},
\]
and let $\widetilde\Omega$ be the component of $\infty$ of
$\widehat{\C}\setminus((K\setminus E)\cup B)$. Then $B\subset Q$ and
\[
  \omega(e;\widetilde\Omega)\ge\omega(e;\Omega)
  \quad(e\subset\partial\Omega\setminus RQ),
  \qquad
  \omega(B;\widetilde\Omega)\ge c_0\omega(E;\Omega).
\]
\end{lemma}

In the normalization of \cite[Lemmas~1.1--1.2]{jw}, where $Q$ has side
$\tfrac14$, the Robin constants $\widehat\gamma_A=-\log\operatorname{cap}A$ satisfy
\[
  \widehat\gamma_B=(1+\varepsilon)\widehat\gamma_E
      +(1-2\varepsilon)\log2
  \ge(1+\varepsilon)\widehat\gamma_E.
\]
Thus \cite[Lemma~1.2]{jw} gives the first comparison, and
\cite[Lemmas~1.1 and~1.3]{jw} give the second. For the disc version, see
\cite[Lemma~0.2]{mak99}; for a detailed proof, see
\cite[Lemma~1 and \S7.2]{ctv}.

\begin{lemma}[Shrinking a disc]\label{lem:shrinking}
Let $E\subset\C$ be compact and $B=\overline B(z,\rho)$ a closed disc
with $\dist(B,E)\ge\rho$. For $0<c<1$,
\[
  \omega\bigl(\overline B(z,c\rho);
       \widehat{\C}\setminus(E\cup\overline B(z,c\rho))\bigr)
  \ge \frac{\log2}{\log(2/c)}
       \omega\bigl(B;\widehat{\C}\setminus(E\cup B)\bigr).
\]
The harmonic measures of subsets of $E$ do not decrease.
\end{lemma}

\begin{proof}
Let $u$ and $v$ be the harmonic-measure functions of $B$ and
$\overline B(z,c\rho)$ in the respective domains. If $u\equiv0$, the
first assertion is immediate. Otherwise the annulus
$\{c\rho<|y-z|<2\rho\}$ lies in the domain of $v$. Indeed, the
annulus $\{\rho<|y-z|<2\rho\}$ is connected, disjoint from $E\cup B$ and
adjacent to $\partial B$; since $u\not\equiv0$, it lies in the domain of
$u$, which is contained in the domain of $v$. Comparison with
the logarithmic barrier gives
\[
  v(y)\ge \frac{\log(2\rho/|y-z|)}{\log(2/c)}.
\]
Hence $v\ge\lambda_0:=\log2/\log(2/c)$ on $\partial B$, and the
maximum principle gives $v\ge\lambda_0u$ in the domain of $u$.
Evaluate at $\infty$. The final assertion follows from
\eqref{eq:carleman}.
\end{proof}

We also use the capacity estimate \cite[Lemma~1.4]{jw}: for
$1\le t\le2$, there is $C_t$ such that
\begin{equation}\label{eq:capacity-content}
  \mathcal H^t_\infty(E)\le C_t\bigl(\operatorname{cap}E\bigr)^t
  \qquad\text{if }E\text{ is compact and }\diam E\le1.
\end{equation}

\subsection{The dimension bound}

\begin{proof}[Proof of Lemma~\ref{lem:counting}]
By affine invariance, assume that $\partial\Omega\subset\tfrac14\D$.
Set $A=\{\alpha_\omega\le\alpha\}\subset J=\supp\omega$ and
$\lambda_* =\lambda(\alpha+2\eta)$. The case $\lambda_*=2$ is
immediate. If $\lambda_*<1$, the bounds above give
$\lambda_* =\alpha+2\eta$. The bounded-overlap cover below gives
$\sum_j r_j^{\alpha+\eta}\le\sum_j\omega(B_j)\le c_B$ for arbitrarily
small radii, so $\dim A\le\alpha+\eta<\lambda_*$. We may therefore assume
$1\le\lambda_*<2$.

Fix $\lambda_*<p\le2$, and choose $0<\theta<\tfrac14$ and
$\sigma>0$ so that $(1+\theta)(\lambda_*+\sigma)<p$. Let
$R=R(\theta)$ and $c_0=c_0(\theta)$ be as in
Lemma~\ref{lem:replacement}, and put $M=2R$.

For small $\delta>0$, Besicovitch's theorem gives a cover of $A$ by
closed discs $B_j=\overline B(z_j,r_j)$, with $z_j\in A$, $r_j\le\delta$
and overlap at most $c_B$, such that
\[
  \omega(E_j)=\omega(B_j)\ge r_j^{\alpha+\eta},
  \qquad E_j=J\cap B_j.
\]
Write $\kappa_j=\operatorname{cap}E_j$. Since harmonic measure does
not charge polar sets, $0<\kappa_j\le r_j$. Let $I(m,k)$ consist of the
indices for which
\[
  2^{-m-1}<r_j\le2^{-m},
  \qquad 2^{-k-1}<\kappa_j/r_j\le2^{-k}.
\]
By \eqref{eq:capacity-content},
\[
  \mathcal H^p_\infty(A)
  \le\sum_j\mathcal H^p_\infty(E_j)
  \le C_p\sum_j\kappa_j^p
  \le C_p\sum_{\substack{m\ge m_0\\ k\ge0}}
       2^{-(m+k)p}\#I(m,k),
  \qquad m_0=\lfloor\log_2(1/\delta)\rfloor.
\]

Fix a nonempty class $I(m,k)$, and put
$\ell=2^{-m}$ and $w=2^{-(m+1)(\alpha+\eta)}$. Thus
$\omega(E_j)\ge w$ in this class. Since $r_j>\ell/2$ and the overlap
is bounded, at most $Cc_BM^2$ centres lie within $3M\ell$ of a given
centre. A greedy selection gives $I'\subset I(m,k)$ with
\[
  \#I'\ge\frac{\#I(m,k)}{Cc_BM^2}
\]
and $3M\ell$-separated centres. Let $E'=\bigcup_{j\in I'}E_j$ and
let $\Omega_0$ be the component of $\infty$ of
$\widehat{\C}\setminus E'$. We have $\Omega\subset\Omega_0$ and
$E'\subset\partial\Omega_0$: each point of $E'$ is a limit of points
of $\Omega$, and lies outside $\Omega_0$. Hence
\eqref{eq:carleman} gives $\omega(E_j;\Omega_0)\ge w$.

Apply Lemma~\ref{lem:replacement} successively to the squares $Q_j$ of
side $4\ell$ centred at $z_j$, replacing each $E_j$ by a disc. The
separation ensures that the current compact set meets $Q_j$ exactly in
$E_j$ at its turn. The squares $RQ_j$ are disjoint, and the current
compact set lies in $\bigcup_j Q_j$. Since the complement of these
disjoint squares is connected, $RQ_j\setminus Q_j$ lies in the
component of infinity. The radii of the replacement discs satisfy
\[
  \rho_j=\tfrac12\kappa_j^{1+\theta}(4\ell)^{-\theta}
  \in\bigl(2\ell\,2^{-(k+4)(1+\theta)},
            2\ell\,2^{-(k+2)(1+\theta)}\bigr].
\]
Every replacement disc has harmonic measure at least $c_0w$, since
the harmonic measures outside the square being replaced never
decrease. The radii differ by a factor less than $8$. Shrinking them
successively to $\rho=\min_j\rho_j$ and applying
Lemma~\ref{lem:shrinking} loses at most a factor
$\log16/\log2=4$, since all shrinking ratios are at least $1/8$.

We obtain $\#I'$ disjoint discs in $\tfrac12\D$ of radius
$\rho<\ell/2$, each with harmonic measure at least $c_0w/4$.
Their centres are $3M\ell$-separated and $3M\ell>M_0\rho$. For
$\delta$ small, uniformly in $m\ge m_0$,
\[
  \tfrac14c_0w\ge2^{-m(\alpha+2\eta)}\ge\rho^{\alpha+2\eta},
\]
so they form a disc configuration and $\#I'\le N_{\alpha+2\eta}(\rho)$. Since
\[
  \rho>2\ell\,2^{-(k+4)(1+\theta)}
       \ge2^{-6}2^{-(m+k)(1+\theta)},
\]
the definition of $\lambda_*$ yields
\[
  \#I(m,k)\le Cc_BM^2N_{\alpha+2\eta}(\rho)
       \le C2^{(m+k)(1+\theta)(\lambda_*+\sigma)}.
\]
With $a=p-(1+\theta)(\lambda_*+\sigma)>0$, summation gives
\[
  \mathcal H^p_\infty(A)
       \le C\sum_{n\ge m_0}(n+1)2^{-na}\longrightarrow0
       \qquad(\delta\to0).
\]
Thus $\mathcal H^p_\infty(A)=0$, and hence $\mathcal H^p(A)=0$.
Letting $p\downarrow\lambda_*$ proves the dimension bound. 

Taking the supremum over $\Omega$ and then letting $\eta\downarrow0$ gives
$$\Phi\le F\le\Lambda,$$
where we use the right-continuity of $\Lambda$.
\end{proof}

\bibliographystyle{plain}

\bibliography{references}
\end{document}